\documentclass[11pt,a4paper]{article}
\usepackage[T1]{fontenc}
\usepackage{lmodern}
\usepackage[margin=27mm]{geometry}
\usepackage{amsmath,amssymb,amsthm,mathtools,booktabs,enumitem,microtype}
\usepackage[hidelinks]{hyperref}
\hypersetup{pdftitle={List-color function thresholds for K2,t and general graphs}}
\numberwithin{equation}{section}
\newtheorem{theorem}{Theorem}[section]
\newtheorem{lemma}[theorem]{Lemma}
\newtheorem{proposition}[theorem]{Proposition}
\newtheorem{corollary}[theorem]{Corollary}
\theoremstyle{remark}
\newtheorem{remark}[theorem]{Remark}
\newcommand{\N}{\mathbb N}
\newcommand{\R}{\mathbb R}
\newcommand{\cN}{\mathcal N}
\newcommand{\cI}{\mathcal I}
\newcommand{\cE}{\mathcal E}
\newcommand{\cC}{\mathcal C}
\newcommand{\Pl}{P_{\ell}}
\newcommand{\taumax}{\tau_{\max}}
\newcommand{\deltamax}{\delta_{\max}}

\setlist[enumerate,1]{label=(\roman*),leftmargin=2em,itemsep=4pt}
\allowdisplaybreaks[1]
\title{List-color function thresholds for $K_{2,t}$ and general graphs}
\author{%
Xiamiao Zhao\thanks{E-mail: \href{mailto:zxm23@mails.tsinghua.edu.cn}{zxm23@mails.tsinghua.edu.cn}.}\quad
Xuyang Yan\thanks{E-mail: \href{mailto:yanxuyan24@mails.tsinghua.edu.cn}{yanxuyan24@mails.tsinghua.edu.cn}.}\quad
Mei Lu\thanks{E-mail: \href{mailto:lumei@tsinghua.edu.cn}{lumei@tsinghua.edu.cn}.}
\\[0.6em]
\small Department of Mathematical Sciences, Tsinghua University\\
\small Beijing 100084, China}
\date{}

\begin{document}
\maketitle
\begin{abstract}
In this paper, we study the list-color function threshold $\tau(G)$, the least integer $k\ge\chi(G)$ such that $\Pl(G,q)=P(G,q)$ for every integer $q\ge k$. For complete bipartite graphs $K_{2,t}$, we locate the threshold between integer bounds that differ by at most one and give an exact formula for almost all $t$. In particular,
\[
\tau(K_{2,t})=\frac{\sqrt t}{2\sqrt{\log2}}+O(1),
\]
resolving a conjecture of Kaul, Kumar, Mudrock, Rewers, Shin and To. For every fixed integer $h\ge3$, we also prove that $\tau(K_{h,t})=\Theta(t/\log t)$.

For general graphs, let $\taumax(m)$ be the maximum list-color function threshold among graphs with at most $m$ edges. We prove
\[
\left(\frac29-o(1)\right)\frac{m}{\log m}\le\taumax(m)\le(4+o(1))\frac{m}{\log m}.
\]
Thus $\taumax(m)=\Theta(m/\log m)$, answering a question of the same authors. We also establish the explicit bound
\[
\tau(G)\le\left\lceil\frac{8m}{\log(m+1)}\right\rceil
\]
for every graph with $m\ge1$ edges.
We apply generating polynomials in this paper, demonstrating the potential of this method in problems related to chromatic polynomials.
\end{abstract}

\par

\section{Introduction}\label{sec:intro}
All graphs are finite and simple, and the graphs in our main results have at least one vertex. For a graph $G$, write $n:=|V(G)|$, $e(G):=|E(G)|$, and $m:=e(G)$. For $v\in V(G)$, denote $\deg_G(v)$ the degree of $v$ and $\Delta(G)$ the maximum degree of $G$. Let $\N$ denote the positive integers, and let $\log$ denote the natural logarithm. For $q\in\N$, a \emph{$q$-list assignment} $L$ assigns a set $L(v)$ of exactly $q$ colors to each vertex $v$. A \emph{proper $L$-coloring} is a proper vertex coloring $c$ with $c(v)\in L(v)$ for every $v\in V(G)$. Let $P(G,L)$ denote the number of proper $L$-colorings of $G$.

 For a positive integer $q$, the value $P(G,q)$ counts proper colorings from the common color set $[q]:=\{1,\ldots,q\}$. The list-color function is defined by
\[
\Pl(G,q):=\min_{L:\,|L(v)|=q\ \text{for every }v\in V(G)}P(G,L).
\]
The minimum exists because the possible values form a nonempty set of nonnegative integers. With every list equal to $[q]$, we have $\Pl(G,q)\le P(G,q)$. For a $q$-list assignment $L$, define $\Delta_L(G):=P(G,L)-P(G,q)$. Thus $\Pl(G,q)=P(G,q)$ if and only if $\Delta_L(G)\ge0$ for every $q$-list assignment $L$. Following Kirov and Naimi~\cite{kn}, we call $G$ \emph{$q$-monophilic} if $\Pl(G,q)=P(G,q)$.

Let $\chi(G)$ denote the chromatic number of $G$. The \emph{list-color function threshold} is
\[
\tau(G):=\min\{k\in\N:k\ge\chi(G),\quad\Pl(G,q)=P(G,q)\text{ for every integer }q\ge k\}.
\]
Donner~\cite{donner} proved that, for every graph $G$, $\Pl(G,q)=P(G,q)$ for all sufficiently large integers $q$. Hence $\tau(G)$ is finite.

Kirov and Naimi~\cite{kn} proved that every cycle is $q$-monophilic for every $q\ge2$, and characterized the connected $2$-monophilic graphs. They also recalled the result of Kostochka and Sidorenko that chordal graphs are $q$-monophilic for every positive integer $q$. Consequently, $\tau(G)=\chi(G)$ whenever $G$ is a cycle or a chordal graph.

Thomassen~\cite{thomassen} and Wang, Qian, and Yan~\cite{wqy} obtained, respectively,
\[
\tau(G)\le n^{10}+1,\qquad
\tau(G)\le\left\lfloor\frac{m-1}{\log(1+\sqrt2)}\right\rfloor+1\qquad(m\ge2),
\]
as also recorded in~\cite{zd}. Dong and Zhang~\cite{dz} subsequently proved that $\tau(G)\le m-1$ when $m\ge4$. Zhang and Dong~\cite{zd} proved that every connected graph with maximum degree $\Delta(G)\ge3$ satisfies $\tau(G)\le\lceil23.41\Delta(G)\rceil$. Coloring counts factor over  components. Thus, if $G$ has components $G_1,\ldots,G_r$, then $\tau(G)=\max\limits_{1\le i\le r}\tau(G_i)$.

In proving our upper bounds for general graphs, we use generating polynomials for forests to compare $P(G,L)$ with $P(G,q)$. Such polynomials have also been used in the study of chromatic zeros, for example by Jenssen, Patel and Regts~\cite{jpr} and by Bencs and Regts~\cite{br}, where the broken-circuit expansion is used to obtain zero-free regions. In our application, we use a vertex ordering to retain the contribution of a family of forests and bound the remaining contribution separately.

We now present the main results.

\subsection{Complete bipartite graphs}
For positive integers $h,t$, let $K_{h,t}$ be the complete bipartite graph with parts of sizes $h$ and $t$, respectively. Kaul, Kumar, Mudrock, Rewers, Shin and To~\cite{threshold}
gave a lower bound of order $\sqrt t$ for $\tau(K_{2,t})$ by
constructing list assignments. They conjectured that $\tau(K_{2,t})=\Theta(\sqrt t)$. Kaul, Kumar, Liu, Mudrock, Rewers, Shin, Tanahara and To~\cite{upper} proved that $\tau(K_{2,t})\le\lceil(t+2.05)/1.24\rceil$ for $t\ge2$.

We determine the leading term of $\tau(K_{2,t})$ and its exact value for almost all positive integers $t$. For real $q>2$ and $t>0$, define
\[
T_0(q):=\frac{4\log2}{-\log(1-(q-1)^{-2})},\qquad
R(t):=1+(1-2^{-4/t})^{-1/2}.
\]
Both functions are increasing, and $R$ is the inverse of $T_0$: $T_0(R(t))=t$ for $t>0$, and $R(T_0(q))=q$ for $q>2$.

\begin{theorem}\label{thm:k2main}
For $t\in\{1,2,3\}$, we have $\Pl(K_{2,t},q)=P(K_{2,t},q)$ for every integer $q\ge2$, and hence $\tau(K_{2,t})=2$.
For integers $t\ge4$, the following statements hold.
\begin{enumerate}
\item We have
\begin{equation}\label{eq:rounding}
\lfloor R(t-3)\rfloor+1\le\tau(K_{2,t})\le\lceil R(t)\rceil.
\end{equation}
The two bounds differ by at most one. Consequently,
\[
\tau(K_{2,t})\in\{\lceil R(t)\rceil-1,\lceil R(t)\rceil\}.
\]
\item We have $\tau(K_{2,t})=\lceil R(t)\rceil$ unless
\[
T_0(q)<t<T_0(q)+3
\]
for some integer $q\ge3$. For every integer $T\ge4$, equality fails for at most $3\lceil R(T)\rceil-6$ positive integers $t\le T$. In particular, the number of exceptions is $O(\sqrt T)$.
\end{enumerate}
\end{theorem}

By Theorem~\ref{thm:k2main},
\[
\tau(K_{2,t})=\frac{\sqrt t}{2\sqrt{\log2}}+O(1).
\]
This resolves the conjecture of Kaul, Kumar, Mudrock, Rewers, Shin and To~\cite{threshold}.

For the proof, we establish the following comparison for each fixed list size $q$ in Section~\ref{sec:k2} and then deduce Theorem~\ref{thm:k2main}.
\begin{theorem}\label{thm:k2comparison}
For every integer $q\ge3$, the following statements hold.
\begin{enumerate}
\item For every integer $t$ with $3\le t\le T_0(q)$, $\Pl(K_{2,t},q)=P(K_{2,t},q)$.
\item For every integer $t\ge T_0(q)+3$, there is an explicit $q$-list assignment $L$ on $K_{2,t}$ such that $P(K_{2,t},L)<P(K_{2,t},q)$.
\end{enumerate}
\end{theorem}

The order of growth changes when $h\ge3$: for each fixed $h$ in this range, the threshold has order $t/\log t$, compared with order $\sqrt t$ when $h=2$.
\begin{theorem}\label{thm:khorder}
For every fixed integer $h\ge3$, $\tau(K_{h,t})=\Theta(t/\log t)$ as $t\to\infty$.
\end{theorem}
We prove Theorem~\ref{thm:khorder} in Section~\ref{subsec:bipartitelower}.

\subsection{The maximum threshold in terms of the number of edges}
Kaul, Kumar, Mudrock, Rewers, Shin and To~\cite{threshold} also studied the maximum threshold
\[
\taumax(m):=\max\{\tau(G):e(G)\le m\}.
\]
They asked for its asymptotic behavior and, in particular, whether $\taumax(m)/\sqrt m\to\infty$. This maximum is well-defined. After isolated vertices are removed, a graph with at most $m$ edges has at most $2m$ vertices. Adding an isolated vertex multiplies both coloring counts by $q$ and leaves $\tau(G)$ unchanged. A nonempty edgeless graph has $\tau(G)=1$.

We prove that $\taumax(m)$ has order $m/\log m$. Our upper bound holds for every graph and is tight up to a constant factor.
\begin{theorem}\label{thm:edges}
The following statements hold.
\begin{enumerate}
\item We have
\begin{equation}\label{eq:edgelimits}
\frac29\le\liminf_{m\to\infty}\frac{\taumax(m)\log m}{m}
\le\limsup_{m\to\infty}\frac{\taumax(m)\log m}{m}\le4.
\end{equation}
Consequently, $\taumax(m)=\Theta(m/\log m)$ and $\taumax(m)/\sqrt m\to\infty$.
\item Every graph $G$ with $m\ge1$ edges satisfies
\begin{equation}\label{eq:explicit}
\tau(G)\le\left\lceil\frac{8m}{\log(m+1)}\right\rceil.
\end{equation}
\end{enumerate}
\end{theorem}

This determines the order of growth of $\taumax(m)$, resolving a question of Kaul, Kumar, Mudrock, Rewers, Shin and To~\cite{threshold}. We also answer their question about the largest difference between the threshold and the list chromatic number. The \emph{list chromatic number} $\chi_\ell(G)$ is the least positive integer $q$ for which every $q$-list assignment has a proper coloring. Kirov and Naimi~\cite{kn} constructed, for every integer $q\ge2$, a graph $H$ with $\chi_\ell(H)\le q$ but $\Pl(H,q)<P(H,q)$.
\begin{corollary}\label{cor:difference}
Let $\deltamax(m):=\max\{\tau(G)-\chi_\ell(G):e(G)\le m\}$. As $m\to\infty$, $\deltamax(m)\sim\taumax(m)$ and hence $\deltamax(m)=\Theta(m/\log m)$.
\end{corollary}

\subsection{A comparison for any vertex ordering}
We next bound $P(G,L)-P(G,q)$  in terms of a vertex ordering and the differences between adjacent lists. Let $G$ be a graph with $n$ vertices and $m$ edges, where $m\ge1$. Fix an ordering $v_1<\cdots<v_n$ of $V(G)$. Let $N_G(v)$ denote the neighborhood of $v$. Orient each edge $v_iv_j$ from $v_i$ to $v_j$ when $i<j$. We call it a \emph{forward edge} with \emph{initial vertex} $v_i$. For $1\le i\le n-1$, define
\[
d_G^+(v_i):=|N_G(v_i)\cap\{v_{i+1},\ldots,v_n\}|,\qquad
d:=\max_i d_G^+(v_i),\qquad J:=\sum_{i=1}^n\binom{d_G^+(v_i)}{2},
\]where $d_G^+(v_n)=0$.
Thus $d_G^+(v_i)$ is the forward degree of $v_i$, and $J$ counts unordered pairs of forward edges with a common initial vertex. When the graph is clear from the context, we write $d^+(v)$ for $d_G^+(v)$. The parameter $d$ depends on the ordering and may be smaller than $\Delta(G)$. For a $q$-list assignment $L$, define
\[
\alpha_{uv}:=q-|L(u)\cap L(v)|=|L(u)\setminus L(v)|\quad(uv\in E(G)),\qquad
D:=\sum_{uv\in E(G)}\alpha_{uv}.
\]
The second expression for $\alpha_{uv}$ follows from $|L(u)|=|L(v)|=q$. For an edge $e=uv$, set $\alpha_e:=\alpha_{uv}$. The next theorem provides a sufficient condition for equality by comparing a positive term from a  expansion with an error term. For real $q>d+1$, define
\[
\Psi_{m,d,J}(q):=\exp\left(-\frac m{q-d-1}\right)-\exp\left(\frac mq\right)
\left(\frac{d-1}q+\frac{2J}{q^2}\right).
\]We call $\exp\left(\frac mq\right)
\left(\frac{d-1}q+\frac{2J}{q^2}\right)$ {\em the error term}.
\begin{theorem}\label{thm:comparison}
For every given ordering of an $n$-vertex graph $G$ with $m\ge1$ edges, every integer $q>d+1$, and every $q$-list assignment $L$, the following statements hold.
\begin{enumerate}
\item We have
\begin{equation}\label{eq:maincomparison}
P(G,L)-P(G,q)\ge Dq^{n-2}\Psi_{m,d,J}(q).
\end{equation}
\item If $\Psi_{m,d,J}(q)>0$, then $\Pl(G,q)=P(G,q)$, and $P(G,L)=P(G,q)$ if and only if all vertices in each  component have the same list.
\end{enumerate}
\end{theorem}
For $q>d+1$, the first term of $\Psi_{m,d,J}(q)$ increases and the error term being subtracted does not increase. Hence, if $\Psi_{m,d,J}(q)>0$, then $\Pl(G,k)=P(G,k)$ for every integer $k\ge q$.

Section~\ref{sec:prelim} introduces the notation and counting estimates. Section~\ref{sec:k2} proves the results for $K_{2,t}$. Section~\ref{sec:general} establishes the comparison for general graphs, and Section~\ref{sec:edges} derives the bounds in terms of the number of edges. Appendix~\ref{app:analytic} gives the estimates used in Section~\ref{sec:k2}. Appendix~\ref{app:explicit} verifies the uniform numerical bound used in Section~\ref{subsec:explicit}.

\section{Notation and preliminaries}\label{sec:prelim}
We introduce the notation and estimates for lists on forests, followed by counting formulas for complete bipartite graphs.

Let $L$ be a list assignment on $G$, where each vertex $v$ is assigned a finite set $L(v)$ of available colors. In Lemma~\ref{lem:bc}, these sets may be empty and need not have the same size. For $A\subseteq E(G)$, let $\cC(A)$ be the collection of vertex sets of the components of $(V(G),A)$, including isolated vertices. If the subgraph of $G$ induced by $A$
 is a forest (simple said $A$ is a forest), then $|\cC(A)|=n-|A|$. Define the weight of $A$ under $L$ by
\[
\omega_L(A):=\prod_{U\in\cC(A)}\left|\bigcap_{v\in U}L(v)\right|.
\]
Thus $\omega_L(A)$ counts the choices of one common color for each component, without requiring different components to receive different colors.

We use the vertex ordering $v_1,\ldots,v_n$ to order the edges lexicographically. For $i<j$ and $k<l$, the edge $v_iv_j$ precedes $v_kv_l$ if $i<k$, or if $i=k$ and $j<l$. For a cycle $C$, the set $E(C)\setminus\{\max E(C)\}$ is a \emph{broken circuit}, where the maximum is taken in this edge ordering. Define
\[
\cN(G):=\{F\subseteq E(G):B\nsubseteq F\text{ for every broken circuit }B\}.
\]
In particular, $\cN(G)$ consists of edge sets that contain no broken circuit. Every member of $\cN(G)$ is a forest, since the edge set of a cycle contains a broken circuit. We also define
\[
\cI(G):=\{F\subseteq E(G):|\{v_iv_j\in F:j>i\}|\le1\text{ for every }i\},\qquad
\cE(G):=\cN(G)\setminus\cI(G).
\]
$F\in\cI(G)$ means that each vertex has at most one neighbor later in the ordering in the graph $(V(G),F)$. The largest edge of a cycle is not incident with its smallest vertex. Every broken circuit therefore contains both cycle edges at its smallest vertex, so it cannot be contained in a member of $\cI(G)$. Thus $\cI(G)\subseteq\cN(G)$, and every member of $\cI(G)$ is a forest. By the definition of $\cI(G)$, every member of $\cE(G)$ contains two forward edges with a common initial vertex.

For equal-sized lists, the following formula appears in Dong and Zhang~\cite[Eq.~(16)]{dz}. We include a short proof for arbitrary finite lists, as required when a vertex has only one available color in Section~\ref{sec:general}.
\begin{lemma}\label{lem:bc}
For every finite list assignment $L$ on $G$,
\begin{equation}\label{eq:bc}
P(G,L)=\sum_{F\in\cN(G)}(-1)^{|F|}\omega_L(F).
\end{equation}
\end{lemma}
\begin{proof}
By the inclusion--exclusion principle over the edge set whose endpoints  receive the same color, we have
\[
P(G,L)=\sum_{A\subseteq E(G)}(-1)^{|A|}\omega_L(A).
\]
For each $A\subseteq E(G)$ containing a broken circuit, choose the smallest edge $e$ whose endpoints are joined by a path of edges in $A$ smaller than $e$. Pair $A$ with the edge set obtained by adding or deleting $e$. All edges smaller than $e$ remain unchanged, so the same edge $e$ is selected for both sets. Their component vertex sets are also unchanged. Thus the paired terms have equal weights and opposite signs, and cancel. The remaining terms are exactly those indexed by $\cN(G)$.
\end{proof}

When all vertices have the same list,~\eqref{eq:bc} is Whitney's broken-circuit formula~\cite{whitney}.

Recall that $\alpha_{uv}=q-|L(u)\cap L(v)|$ for a $q$-list assignment $L$.
\begin{lemma}[{\cite{dz}}]\label{lem:forestloss}
For a forest $F\subseteq E(G)$ and a $q$-list assignment $L$ on $G$,
\begin{equation} \label{eq:forestloss}
0\le q^{n-|F|}-\omega_L(F)\le q^{n-|F|-1}\sum_{e\in F}\alpha_e.
\end{equation}
\end{lemma}

For a complete bipartite graph, we count colorings by fixing the colors on one part first. The vertices in the other part can then be colored independently. This gives the formulas used below to compare $P(K_{h,t},L)$ with $P(K_{h,t},q)$. Let $L$ be a $q$-list assignment on $K_{h,t}$. Write its two parts as $\{x_1,\ldots,x_h\}$ and $\{y_1,\ldots,y_t\}$, with lists $A_1,\ldots,A_h$ and $B_1,\ldots,B_t$, respectively. For a tuple $\mathbf c=(c_1,\ldots,c_h)\in\prod_{j=1}^h A_j$, define $r_i(\mathbf c):=|\{c_1,\ldots,c_h\}\cap B_i|$, $1\le i\le t$. Each vertex $y_i$ has $q-r_i(\mathbf c)$ available colors, so
\begin{equation}\label{eq:bipartitecount}
P(K_{h,t},L)=\sum_{\mathbf c\in\prod_{j=1}^h A_j}\prod_{i=1}^t(q-r_i(\mathbf c)).
\end{equation}
The following reduction follows from the color-replacement argument in the proof of Lemma~5 of Kaul, Kumar, Liu, Mudrock, Rewers, Shin, Tanahara and To~\cite{upper}.
\begin{lemma}\label{lem:reduction}
For every $q$-list assignment $L$ on $K_{h,t}$, there is a $q$-list assignment $L'$ on $K_{h,t}$ such that
\[
L'(x_j)=A_j\quad(1\le j\le h),\qquad
L'(y_i)\subseteq\bigcup_{j=1}^h A_j\quad(1\le i\le t),
\]
and $P(K_{h,t},L')\le P(K_{h,t},L)$.
\end{lemma}

For nonnegative integers $a,j$, the falling factorial is $(a)_j:=a(a-1)\cdots(a-j+1)$ with $(a)_0:=1$ and $(a)_j=0$ for $j>a$. Let $\left\{\begin{smallmatrix}h\\j\end{smallmatrix}\right\}$ denote the number of partitions of an $h$-element set into $j$ nonempty blocks. For $1\le j\le h$, the inclusion--exclusion principle gives
\[
\left\{\begin{matrix}h\\j\end{matrix}\right\}
=\frac1{j!}\sum_{\ell=0}^j(-1)^{j-\ell}\binom j\ell\ell^h.
\]
If exactly $j$ distinct colors are used on the first part of $K_{h,t}$, their equality classes form such a partition. Assigning distinct colors to the blocks gives $(q)_j$ choices. Each vertex in the other part then has $q-j$ choices. Hence
\begin{equation}\label{eq:ordinarybip}
P(K_{h,t},q)=\sum_{j=1}^h\left\{\begin{matrix}h\\j\end{matrix}\right\}(q)_j(q-j)^t\qquad(q\ge h).
\end{equation}

\section{The threshold for \texorpdfstring{$K_{2,t}$}{K2,t}}\label{sec:k2}
We first compare the number of list colorings with the ordinary coloring count. We then prove Theorem~\ref{thm:k2comparison}(i) throughout the range $3\le t\le T_0(q)$ and use a four-list construction to prove (ii). Finally, we deduce Theorem~\ref{thm:k2main} from these two comparisons.

Unless otherwise stated, we assume $q\ge3$ and $L$ is a $q$-list assignment on $K_{2,t}$. Let $A,B$ be the lists at the two vertices in the part of size two, and let $C_1,\ldots,C_t$ be the lists at the vertices in the other part. By Lemma~\ref{lem:reduction}, it suffices to consider assignments with $C_i\subseteq A\cup B$ for every $ i\in [t]$. Define $C_0:=A\cap B$ and $r:=q-|C_0|$. Then $|A\setminus B|=|B\setminus A|=r$. For $i\in[t]$, define
\[
z_i:=|C_0\setminus C_i|,\qquad u_i:=|(A\setminus B)\cap C_i|,\qquad
v_i:=|(B\setminus A)\cap C_i|,\qquad Z:=\sum_{i=1}^t z_i.
\]
Thus $Z$ counts the total number of missing occurrences of common colors in the lists $C_i$. Since $|C_i|=q-r-z_i+u_i+v_i=q$ and $u_i,v_i\le r$ for any $i\in[t]$, we have
\begin{equation}\label{eq:k2parameters}
u_i+v_i=r+z_i,\qquad 0\le z_i\le r.
\end{equation}
By counting according to whether the two colors on the part of size two coincide, we obtain
\begin{equation}\label{eq:k2ordinary}
P(K_{2,t},q)=q(q-1)^t+q(q-1)(q-2)^t.
\end{equation}
For $(a,b)\in A\times B$, define $f_i(a,b):=q-|\{a,b\}\cap C_i|$, $i\in[t]$. After the two vertices receive colors $a,b$, the remaining vertices can be colored independently. The number $\prod_{i=1}^t f_i(a,b)$ of proper $L$-colorings extending these choices is called the \emph{contribution} of the ordered pair $(a,b)$. Summing over all such pairs, we obtain
\[
P(K_{2,t},L)=\sum_{(a,b)\in A\times B}\prod_{i=1}^t f_i(a,b).
\]
If $a\ne b$, then $f_i(a,b)\ge q-2$ for every $i$, so each such pair contributes at least $(q-2)^t$.

\subsection{A lower bound for the list-coloring count}
\begin{lemma}\label{lem:k2estimate}
Let $r\ge1$. Then
\begin{equation}\label{eq:k2estimate}
\begin{aligned}
P(K_{2,t},L)\ge{}&(q-r)(q-1)^t+Z(q-1)^{t-1}\\
&+[q(q-1)-r(r-1)](q-2)^t\\
&+r^2(q-1)^t\left(\frac q{q-1}\right)^{-Z/r}
\left(1-\frac1{(q-1)^2}\right)^{\frac1{r^2}\sum_i u_iv_i}.
\end{aligned}
\end{equation}
Moreover,
\begin{equation}\label{eq:k2uv}
\sum_{i=1}^t u_iv_i\le\frac{r^2t}4+\frac{3rZ}4.
\end{equation}
\end{lemma}
\begin{proof}
For $c\in C_0$, let $r_c:=|\{i\in[t]:c\notin C_i\}|$. The pair $(c,c)$ assigns color $c$ to both vertices in the part of size two. Its contribution, in the sense defined above, is
\[
\begin{aligned}
\prod_{i=1}^t f_i(c,c)&=q^{r_c}(q-1)^{t-r_c}
=(q-1)^t\left(1+\frac1{q-1}\right)^{r_c}\\
&\ge(q-1)^t\left(1+\frac{r_c}{q-1}\right)
=(q-1)^t+r_c(q-1)^{t-1},
\end{aligned}
\]
where the inequality is Bernoulli's inequality. Since $\sum_{c\in C_0}r_c=Z$, we have 
\[
\sum_{c\in C_0}\prod_{i=1}^t f_i(c,c)\ge\sum_{c\in C_0}\big[(q-1)^t+r_c(q-1)^{t-1}\big]
=(q-r)(q-1)^t+Z(q-1)^{t-1}.
\]
Fix $i\in[t]$ and consider the $r^2$ ordered pairs $(a,b)$ with $a\in A\setminus B$ and $b\in B\setminus A$. There are $u_i$ choices for $a$ in $C_i$ and $v_i$ choices for $b$ in $C_i$. Exactly $u_iv_i$ pairs have both colors in $C_i$. For each such pair, $f_i(a,b)=q-2$. Similarly, exactly $(r-u_i)(r-v_i)$ pairs have neither color in $C_i$, and their factors are $q$. Since $u_i+v_i=r+z_i$ by~\eqref{eq:k2parameters},
\[
(r-u_i)(r-v_i)=r^2-r(u_i+v_i)+u_iv_i=u_iv_i-rz_i.
\]
Every remaining pair has exactly one color in $C_i$, so its factor is $q-1$. Therefore
\[
\begin{aligned}
\prod_{(a,b)\in(A\setminus B)\times(B\setminus A)} f_i(a,b)
&=(q-2)^{u_iv_i}q^{(r-u_i)(r-v_i)}(q-1)^{r^2-u_iv_i-(r-u_i)(r-v_i)}\\
&=(q-1)^{r^2}\left(1-\frac1{(q-1)^2}\right)^{u_iv_i}
\left(\frac q{q-1}\right)^{-rz_i}.
\end{aligned}
\]
Applying the arithmetic--geometric mean inequality to the contributions of these $r^2$ pairs, we obtain
\begin{equation}\label{eq:k2amgm}
\begin{aligned}
&\sum_{(a,b)\in(A\setminus B)\times(B\setminus A)}\prod_{i=1}^t f_i(a,b)\\
&\quad\ge r^2\left(\prod_{i=1}^t\prod_{(a,b)\in(A\setminus B)\times(B\setminus A)}f_i(a,b)\right)^{1/r^2}\\
&\quad=r^2(q-1)^t\left(\frac q{q-1}\right)^{-Z/r}
\left(1-\frac1{(q-1)^2}\right)^{\frac1{r^2}\sum_i u_iv_i}.
\end{aligned}
\end{equation}
The other $q(q-1)-r(r-1)$ pairs have distinct colors, so their total contribution is at least $[q(q-1)-r(r-1)](q-2)^t$. Adding these contributions proves~\eqref{eq:k2estimate}. Finally, $u_i+v_i=r+z_i$ and $z_i\le r$ imply
\[
u_iv_i\le\frac{(r+z_i)^2}4\le\frac{r^2}4+\frac{3rz_i}4.
\]
Summing over $i$ proves~\eqref{eq:k2uv}.
\end{proof}

\subsection{Equality for \texorpdfstring{$t\le T_0(q)$}{t <= T0(q)}}
For $0<y\le\frac12$, define
\[
A_y:=\left(\frac{1-y}{1+y}\right)^{1/4},\qquad
B_y:=\left(\frac{(1-y)^3}{1+y}\right)^{1/4}.
\]
For each integer $q\ge3$, set $y:=\frac1{q-1}$ and define
\[
g_q(u,t):=yu-1+2(1-y^2)^{t/4}B_y^u-(1-y)^t\qquad(u\ge0,\ t\in\R).
\]
Lemma~\ref{lem:analytic} in Appendix~\ref{app:analytic} collects the elementary function inequalities for $A_y$, $B_y$ and $g_q$ used below. These analytic calculations are deferred to the appendix so that they do not interrupt the graph-coloring proof.

\begin{proof}[Proof of  Theorem~\ref{thm:k2comparison}(i)]
Fix $q\ge3$ and $3\le t\le T_0(q)$. Our aim is to prove $\Delta_L(K_{2,t})\ge0$ for every $q$-list assignment $L$, which implies $\Pl(K_{2,t},q)=P(K_{2,t},q)$. If $r=0$, then $C_i=A=B$ for every $i\in[t]$, and the equality holds. If $r=1$, then $u_i,v_i\in\{0,1\}$ and $u_i+v_i=1+z_i$ for every $i\in[t]$ by~\eqref{eq:k2parameters}. Thus $u_iv_i=z_i$, and hence $\sum_{i=1}^t u_iv_i=Z$. Substituting this identity into~\eqref{eq:k2estimate} and subtracting the ordinary coloring count in~\eqref{eq:k2ordinary}, we obtain
\[
\Delta_L(K_{2,t})\ge(q-1)^t\left[\frac Z{q-1}-1+\left(1-\frac1{q-1}\right)^Z\right].
\]
For this case, it suffices to show that the expression in square brackets is nonnegative. Since $Z$ is a nonnegative integer, Bernoulli's inequality implies
\[
\left(1-\frac1{q-1}\right)^Z\ge1-\frac Z{q-1}.
\]
Therefore $\Delta_L(K_{2,t})\ge0$.

It remains to consider $r\ge2$. Set $y:=\frac1{q-1}$. Since $z_i\le r$ for every $i\in[t]$, we have $0\le Z\le rt$. By~\eqref{eq:k2uv},
\[
\frac1{r^2}\sum_{i=1}^t u_iv_i\le\frac t4+\frac{3Z}{4r}.
\]
As $0<1-y^2<1$, this implies
\[
\begin{aligned}
(1+y)^{-Z/r}(1-y^2)^{\frac1{r^2}\sum_{i=1}^t u_iv_i}
&\ge(1+y)^{-Z/r}(1-y^2)^{t/4+3Z/(4r)}\\
&=(1-y^2)^{t/4}B_y^{Z/r},
\end{aligned}
\]
where $B_y=(1+y)^{-1}(1-y^2)^{3/4}$. Substituting this bound into~\eqref{eq:k2estimate} and subtracting~\eqref{eq:k2ordinary}, we obtain
\[
\begin{aligned}
\Delta_L(K_{2,t})\ge{}&-r(q-1)^t+Z(q-1)^{t-1}\\
&+r^2(q-1)^t(1-y^2)^{t/4}B_y^{Z/r}-r(r-1)(q-2)^t.
\end{aligned}
\]
Define
\begin{equation}\label{eq:k2wkappa}
w:=(1-y^2)^{t/4},\qquad \kappa:=\frac{4\log(1-y)}{\log(1-y^2)}>4.
\end{equation}
The definitions of $w$ and $\kappa$ in~\eqref{eq:k2wkappa} imply $w^\kappa=(1-y)^t$, and $t=T_0(q)$ corresponds to $w=\frac12$. Substituting these expressions into the lower bound for $\Delta_L(K_{2,t})$ obtained from~\eqref{eq:k2estimate} and~\eqref{eq:k2ordinary}, and factoring out $r(q-1)^t$, we obtain
\begin{equation}\label{eq:k2concavity}
\Delta_L(K_{2,t})\ge r(q-1)^t\left[\frac{yZ}r-1+rwB_y^{Z/r}-(r-1)w^\kappa\right].
\end{equation}
With $q,r,Z$ fixed, $\frac{yZ}r-1+rwB_y^{Z/r}-(r-1)w^\kappa$ is concave. This allows the first two cases below to be handled by checking two endpoints.
Define $w_0:=(1-y^2)^{\frac14\max\{1,Z/r\}}$. Since $\max\{1,Z/r\}\le t\le T_0(q)$, the actual value of $w$ lies in $[\frac12,w_0]$. A concave function is bounded below by the line segment joining its endpoint values. Thus, in the first two cases, nonnegativity at $w=\frac12$ and $w=w_0$ suffices. All list parameters are fixed in this comparison. The endpoints need not correspond to integer values of $t$ or to list assignments.

\medskip\noindent\textit{Case 1: $r\ge3$.}
Since $Z/r\le t$ and $(1-y^2)^{1/4}B_y=1-y$, we have $wB_y^{Z/r}\ge wB_y^t=w^\kappa$. Thus $rwB_y^{Z/r}-(r-1)w^\kappa\ge3wB_y^{Z/r}-2w^\kappa$, and~\eqref{eq:k2concavity} implies
\[
\Delta_L(K_{2,t})\ge r(q-1)^t F_1(w),
\]
where $F_1(w):=\frac{yZ}r-1+3wB_y^{Z/r}-2w^\kappa$. The function $F_1$ is concave on $[\frac12,w_0]$. At $w=w_0$, Lemma~\ref{lem:analytic}(iii) implies
\[
F_1(w_0)\ge g_q\left(\frac Zr,\max\left\{1,\frac Zr\right\}\right)\ge0.
\]
At $w=\frac12$, Lemma~\ref{lem:analytic}(i)--(ii) and minimization of $u-1+\frac32e^{-3u/2}$ over $u\ge0$ imply
\[
\begin{aligned}
F_1\left(\frac12\right)&\ge\frac{yZ}r-1+\frac32e^{-3yZ/(2r)}-\frac18\\
&\ge\frac23\left(1+\log\frac94\right)-1-\frac18>0.
\end{aligned}
\] Concavity therefore proves $F_1(w)\ge0$ for every $w\in[\frac12,w_0]$. The bound $\Delta_L(K_{2,t})\ge r(q-1)^tF_1(w)$ then implies $\Delta_L(K_{2,t})\ge0$ in this case.

\medskip\noindent\textit{Case 2: $r=2$ and $Z>0$.}
For $j\in\{1,2\}$, let $n_j:=|\{i\in[t]:z_i=j\}|$. Then $Z=n_1+2n_2$. By~\eqref{eq:k2parameters}, for $i\in[t]$
\[
u_iv_i\le\begin{cases}1,&z_i=0,\\2,&z_i=1,\\4,&z_i=2,\end{cases}
\qquad\text{so}\qquad\sum_{i=1}^t u_iv_i\le t+n_1+3n_2.
\]
By~\eqref{eq:k2estimate},~\eqref{eq:k2ordinary} and this sharper estimate, we obtain
\begin{equation}\label{eq:k2F2}
\Delta_L(K_{2,t})\ge(q-1)^tF_2(w),
\end{equation}
where $F_2(w):=yZ-2+4wA_y^{n_1}B_y^{n_2}-2w^\kappa$. Fix $n_1,n_2$, so $Z$ and $w_0$ are fixed. The function $F_2$ is concave in $w$. Since $B_y=A_y^2(1-y^2)^{1/4}\le A_y^2$, we have $A_y^{n_1}B_y^{n_2}\ge B_y^{Z/2}$. Lemma~\ref{lem:analytic}(iii) therefore implies
\[
F_2(w_0)\ge2g_q\left(\frac Z2,\max\left\{1,\frac Z2\right\}\right)\ge0.
\]
At the other endpoint, the product inequality $A_y^{n_1}B_y^{n_2}\ge1-n_1(1-A_y)-n_2(1-B_y)$ and Lemma~\ref{lem:analytic}(i) imply
\[
2A_y^{n_1}B_y^{n_2}\ge2-y(n_1+2n_2)+\frac{(n_1+n_2)y^2}{16}.
\]
Since $n_1+n_2\ge1$, the linear terms cancel and
\[
F_2\left(\frac12\right)\ge\frac{y^2}{16}-2(1-y)^{T_0(q)}\ge\frac{y^2}{32}>0
\]
by Lemma~\ref{lem:analytic}(ii). Concavity proves $F_2(w)\ge0$ for every $w\in[\frac12,w_0]$. By~\eqref{eq:k2F2}, we therefore obtain $\Delta_L(K_{2,t})\ge0$ in this case.

\medskip\noindent\textit{Case 3: $r=2$ and $Z=0$.}
When $Z=0$, the positive correction used in Case 2 vanishes, so we use a sharper bound for the mixed pairs. Every common color belongs to every $C_i$. The pairs $(c,c)$ with $c\in C_0$ contribute $(q-2)(q-1)^t$ in total. The pairs $(c,d)$ with distinct $c,d\in C_0$ contribute $(q-2)(q-3)(q-2)^t$ in total. By~\eqref{eq:k2amgm} and~\eqref{eq:k2uv}, the pairs in $(A\setminus B)\times(B\setminus A)$ contribute at least $4(q-1)^t\bigl(1-(q-1)^{-2}\bigr)^{t/4}=4(q-1)^t w$.

For each $c\in(A\setminus B)\cup(B\setminus A)$, define $\nu(c):=|\{i\in[t]:c\in C_i\}|$. Since each $C_i$ contains exactly two colors from this union, $\sum_{c\in(A\setminus B)\cup(B\setminus A)}\nu(c)=2t$. The mixed pairs consist of one common color and one color from this union. By the arithmetic--geometric mean inequality, their total contribution is at least
\[
(q-2)\sum_{c\in(A\setminus B)\cup(B\setminus A)}(q-2)^{\nu(c)}(q-1)^{t-\nu(c)}
\ge4(q-2)[(q-2)(q-1)]^{t/2}.
\]
By these estimates and~\eqref{eq:k2ordinary}, we have
\[
\begin{aligned}
\Delta_L(K_{2,t})\ge{}&(4w-2)(q-1)^t+4(q-2)[(q-2)(q-1)]^{t/2}
-(4q-6)(q-2)^t\\
\ge{}&(q-1)^t(1-y)^{t/2}\big[4(q-2)-(4q-6)(1-y)^{t/2}\big]>0.
\end{aligned}
\]
Indeed, $t\le T_0(q)$ implies $w\ge\frac12$, while $t\ge3$ implies $(1-y)^{t/2}\le1-y$ and
\[
4(q-2)-(4q-6)(1-y)=\frac{2(q-2)}{q-1}>0.
\]
Consequently, $\Delta_L(K_{2,t})>0$ in this case. The three cases complete the proof.
\end{proof}

\subsection{A four-list construction}
We now construct list assignments with fewer colorings than $P(K_{2,t},q)$ when $t\ge T_0(q)+3$. Let $C_0$ be a set of $q-2$ colors, and choose four distinct colors $x_1,x_2,y_1,y_2$ outside $C_0$. Assign to the two vertices in the part of size two the lists $A:=C_0\cup\{x_1,x_2\}$ and $B:=C_0\cup\{y_1,y_2\}$. For $i,j\in\{1,2\}$, assign to $m_{ij}$ vertices in the other part the list $C_0\cup\{x_i,y_j\}$, where each $m_{ij}$ is a nonnegative integer and $\sum_{i,j\in\{1,2\}}m_{ij}=t$. These four list types are used by Kaul, Kumar, Mudrock, Rewers, Shin and To~\cite{threshold}. We first allow arbitrary multiplicities and then choose them to be balanced. Define $R_i:=m_{i1}+m_{i2}$ and $T_j:=m_{1j}+m_{2j}$ for $i,j\in\{1,2\}$.

\begin{lemma}\label{lem:fourtype}
Let $L$ be the $q$-list assignment constructed above with multiplicities $m_{ij}$. Then
\begin{equation}\label{eq:fourtype}
\begin{aligned}
P(K_{2,t},L)={}&(q-2)(q-1)^t+(q-2)(q-3)(q-2)^t\\
&+\sum_{i,j=1}^2(q-2)^{m_{ij}}q^{m_{3-i,3-j}}(q-1)^{t-m_{ij}-m_{3-i,3-j}}\\
&+(q-2)\sum_{i=1}^2\big[(q-2)^{R_i}(q-1)^{t-R_i}
+(q-2)^{T_i}(q-1)^{t-T_i}\big].
\end{aligned}
\end{equation}
\end{lemma}
\begin{proof}
There are $q-2$ pairs $(c,c)$ with $c\in C_0$, each contributing $(q-1)^t$ to $P(K_{2,t},L)$. There are $(q-2)(q-3)$ pairs $(c,d)$ with distinct $c,d\in C_0$, each contributing $(q-2)^t$ to $P(K_{2,t},L)$. For the pair $(x_i,y_j)$, a list of type $(i,j)$ contains both colors, a list of type $(3-i,3-j)$ contains neither, and each other type contains exactly one. This pair therefore contributes $(q-2)^{m_{ij}}q^{m_{3-i,3-j}}(q-1)^{t-m_{ij}-m_{3-i,3-j}}$ to $P(K_{2,t},L)$. For each $c\in C_0$, the mixed pairs $(x_i,c)$ and $(c,y_j)$ contribute $(q-2)^{R_i}(q-1)^{t-R_i}$ and $(q-2)^{T_j}(q-1)^{t-T_j}$, respectively, to $P(K_{2,t},L)$. Adding these contributions proves~\eqref{eq:fourtype}.
\end{proof}

\begin{proof}[Proof of Theorem~\ref{thm:k2comparison}(ii)]
Fix $q\ge3$ and $t\ge T_0(q)+3$. Set $s:=\lfloor t/4\rfloor$ and $\varepsilon:=t-4s\in\{0,1,2,3\}$. Assign each of the four list types to $s$ vertices. For the remaining $\varepsilon$ vertices, use the first $\varepsilon$ lists in the following order:
\[
C_0\cup\{x_1,y_1\},\qquad C_0\cup\{x_2,y_2\},\qquad C_0\cup\{x_1,y_2\}.
\]
This order ensures that  $m_{i1}+m_{i2},m_{1i}+m_{2i}\in\{\lfloor t/2\rfloor,\lceil t/2\rceil\}$ for  $i=1,2$. Factoring out $(q-1)^t$ from the contribution of the four pairs $(x_i,y_j)$, we obtain
\[
\begin{aligned}
&\sum_{i,j=1}^2(q-2)^{m_{ij}}q^{m_{3-i,3-j}}(q-1)^{t-m_{ij}-m_{3-i,3-j}}\\
&\quad=(q-1)^t\begin{cases}
4\left(1-\dfrac1{(q-1)^2}\right)^s,&\varepsilon=0,1,\\[5pt]
2\left(2-\dfrac1{(q-1)^2}\right)\left(1-\dfrac1{(q-1)^2}\right)^s,&\varepsilon=2,3.
\end{cases}
\end{aligned}
\]
For $0\le x\le1$, the inequality $2\sqrt{1-x}\le2-x$ follows from $(1-\sqrt{1-x})^2\ge0$. With $x:=1/(q-1)^2$, this inequality and $0<1-x<1$ bound the contribution of the four pairs $(x_i,y_j)$, in all four residue classes, by
\[
2(q-1)^t\left(2-\frac1{(q-1)^2}\right)\left(1-\frac1{(q-1)^2}\right)^{(t-3)/4}
\le2(q-1)^t-(q-1)^{t-2},
\]
where the last inequality uses $t\ge T_0(q)+3$ and $(1-\frac1{(q-1)^2})^{T_0(q)/4}=\frac12$.

For this balanced assignment,  $m_{i1}+m_{i2}\ge\lfloor t/2\rfloor\ge(t-1)/2\ge T_0(q)/2+1$ (resp. $m_{1i}+m_{2i}\ge\lfloor t/2\rfloor\ge(t-1)/2\ge T_0(q)/2+1$) for $i=1,2$. Lemma~\ref{lem:analytic}(ii) therefore bounds the total contribution of the ordered pairs $(x_i,c)$ and $(c,y_j)$, where $c\in C_0$ and $i,j\in\{1,2\}$, namely the last term in~\eqref{eq:fourtype}, by
\[
\begin{aligned}
&(q-2)\sum_{i=1}^2\big[(q-2)^{R_i}(q-1)^{t-R_i}+(q-2)^{T_i}(q-1)^{t-T_i}\big]\\
&\quad\le4(q-2)(q-1)^t\left(\frac{q-2}{q-1}\right)^{T_0(q)/2+1}\\
&\quad\le(q-1)^t\frac{4(q-2)^2}{q-1}4^{-(q-1)}\le(q-1)^{t-2}.
\end{aligned}
\]
The last inequality is equivalent to $u(u-1)^2\le4^{u-1}$ for integers $u:=q-1\ge2$, which follows by induction. Substituting these bounds into~\eqref{eq:fourtype}, we conclude that
\begin{equation}\label{eq:k2strict}
\begin{aligned}
P(K_{2,t},L)&\le q(q-1)^t+(q-2)(q-3)(q-2)^t\\
&=P(K_{2,t},q)-(4q-6)(q-2)^t<P(K_{2,t},q).
\end{aligned}
\end{equation}
This proves (ii) for all four residue classes of $t$.
\end{proof}

\subsection{Proof of Theorem~\ref{thm:k2main}}
We now translate Theorem~\ref{thm:k2comparison} into bounds on $\tau(K_{2,t})$.

\begin{proof}[Proof of Theorem~\ref{thm:k2main}]
For $t=1$ and every integer $q\ge2$, coloring the center of $K_{2,1}$ first gives at least $q(q-1)^2=P(K_{2,1},q)$ colorings from every $q$-list assignment. Assigning the same list to every vertex attains this bound. For $t=2$, the graph $K_{2,2}=C_4$ satisfies $\Pl(K_{2,2},q)=P(K_{2,2},q)$ for every integer $q\ge2$ by Kirov and Naimi~\cite{kn}. For $t=3$, Kirov and Naimi~\cite{kn} proved that $\Pl(K_{2,3},2)=2=P(K_{2,3},2)$. For every integer $q\ge3$, we have $T_0(q)\ge T_0(3)=4\log2/\log(4/3)>3$. Theorem~\ref{thm:k2comparison}(i) therefore gives $\Pl(K_{2,3},q)=P(K_{2,3},q)$ for these values of $q$. As $\chi(K_{2,t})=2$ for $t=1,2,3$, we obtain $\tau(K_{2,t})=2$ in all three cases.

Recall that $R(t)=1+(1-2^{-4/t})^{-1/2}$, the inverse of $T_0$. If $t\ge4$ and $q\ge\lceil R(t)\rceil$ is an integer, then $q\ge3$ by $R(t)>2$ and $T_0(q)\ge t$. By Theorem~\ref{thm:k2comparison}(i), we have $\Pl(K_{2,t},q)=P(K_{2,t},q)$ for every integer $q\ge\lceil R(t)\rceil$. Thus $\tau(K_{2,t})\le\lceil R(t)\rceil$.

To prove the lower bound for every $t\ge4$, we first consider $q=2$. Assign the lists $\{a_1,a_2\}$ and $\{b_1,b_2\}$ to the two vertices in the part of size two, where the four colors are distinct. Assign the four lists $\{a_i,b_j\}$, $i,j\in\{1,2\}$, to four vertices in the other part, and arbitrary two-element lists to the remaining vertices. If the first two vertices receive colors $a_i,b_j$, the vertex with list $\{a_i,b_j\}$ has no available color. Thus
\[
\Pl(K_{2,t},2)=0<2=P(K_{2,t},2)
\]
which implies $\tau(K_{2,t})\ge3$. Now fix an integer $t\ge4$ and choose $q=\lfloor R(t-3)\rfloor\ge2$. If $q=2$, the required lower bound follows from this construction. If $q\ge3$, then $T_0(q)\le t-3$, and Theorem~\ref{thm:k2comparison}(ii) implies $\Pl(K_{2,t},q)<P(K_{2,t},q)$. In both cases,
\[
\tau(K_{2,t})\ge q+1=\lfloor R(t-3)\rfloor+1.
\]
To compare the two bounds, use $s<-\log(1-s)<s/(1-s)$ for $0<s<1$ to obtain
\begin{equation}\label{eq:T0bounds}
4\log2\big((x-1)^2-1\big)<T_0(x)<4\log2\,(x-1)^2\qquad(x>2).
\end{equation}
It follows that
\[
T_0(x+1)-T_0(x)>8(x-1)\log2>3.
\]
Taking $x=R(t-3)$, we obtain $T_0(x)=t-3$ and $T_0(x+1)>t$. Since $T_0$ is increasing,
\[
R(t)-R(t-3)<1\qquad(t>3).
\]
The two integer bounds in~\eqref{eq:rounding} therefore differ by at most one. This proves (i).

For (ii), if $\tau(K_{2,t})<\lceil R(t)\rceil$ for an integer $t\ge4$, then~\eqref{eq:rounding} implies $\lfloor R(t-3)\rfloor+1<\lceil R(t)\rceil$. Hence there is an integer $q$ satisfying
\[
R(t-3)<q<R(t),\qquad\text{equivalently}\qquad T_0(q)<t<T_0(q)+3.
\]
Here $q\ge3$ by $R(t-3)>2$. If $t\le T$, then $q<R(T)$. So there are at most $\lceil R(T)\rceil-3$ possible integers $q\ge3$. Each interval $(T_0(q),T_0(q)+3)$ contains at most three integers. Thus there are at most $3(\lceil R(T)\rceil-3)$ exceptions with $4\le t\le T$. Including the three initial exceptions $t=1,2,3$, for which $\tau(K_{2,t})=2<3=\lceil R(t)\rceil$, proves the stated bound.

Finally, inverting~\eqref{eq:T0bounds}, we obtain
\begin{equation}\label{eq:Rbounds}
1+\sqrt{\frac t{4\log2}}<R(t)<1+\sqrt{1+\frac t{4\log2}}\qquad(t>0).
\end{equation}
In particular, $R(T)=O(\sqrt T)$, completing (ii). Combining~\eqref{eq:Rbounds} with~\eqref{eq:rounding}, we have
\begin{equation}\label{eq:taubounds}
1+\sqrt{\frac{t-3}{4\log2}}<\tau(K_{2,t})<2+\sqrt{1+\frac t{4\log2}}\qquad(t\ge4).
\end{equation}
Both bounds are $\frac{\sqrt t}{2\sqrt{\log2}}+O(1)$, which proves the stated asymptotic formula.
\end{proof}

\begin{remark}\label{rem:oscillation}
As $t$ tends to infinity through the positive integers,
\[
\liminf_{t\to\infty}\left(\tau(K_{2,t})-\frac{\sqrt t}{2\sqrt{\log2}}\right)=1,
\qquad
\limsup_{t\to\infty}\left(\tau(K_{2,t})-\frac{\sqrt t}{2\sqrt{\log2}}\right)=2.
\]
\end{remark}
\begin{proof}
After subtracting $\frac{\sqrt t}{2\sqrt{\log2}}$ from~\eqref{eq:taubounds}, the bounding expressions tend to $1$ and $2$. Thus the lower limit is at least $1$ and the upper limit is at most $2$. We exhibit subsequences attaining both values.

For each integer $q\ge4$, define
\[
s_q:=\lceil T_0(q-1)+3\rceil,\qquad t_q:=\lfloor T_0(q)\rfloor.
\]
The gap estimate above implies $T_0(q)-T_0(q-1)>8(q-2)\log2>4$, so $s_q\le t_q$. By Theorem~\ref{thm:k2comparison}(ii) at $q-1$ and Theorem~\ref{thm:k2comparison}(i) at each integer at least $q$,
\[
\tau(K_{2,s_q})=\tau(K_{2,t_q})=q.
\]
By~\eqref{eq:T0bounds},
\[
s_q=4\log2\,(q-2)^2+O(1),\qquad t_q=4\log2\,(q-1)^2+O(1).
\]
Consequently,
\[
\tau(K_{2,t_q})-\frac{\sqrt{t_q}}{2\sqrt{\log2}}\longrightarrow1,
\qquad
\tau(K_{2,s_q})-\frac{\sqrt{s_q}}{2\sqrt{\log2}}\longrightarrow2.
\]
\end{proof}

\section{A comparison for general graphs using forests}\label{sec:general}
We prove Theorem~\ref{thm:comparison} by splitting $P(G,L)$ into the contribution from $\cI(G)$ and a remainder. After a product formula and a vertex-deletion recurrence in Section~\ref{subsec:identities}, we bound the difference for the first part in Section~\ref{subsec:fixed} and the difference for the remainder in Section~\ref{subsec:remainder}. Combining these bounds proves the theorem.

\subsection{Notation and basic identities}\label{subsec:identities}
Recall the vertex ordering and $\alpha_{uv}$ defined in Section~\ref{sec:intro}, and the families $\cI(G)$ and $\cE(G)$ defined in Section~\ref{sec:prelim}. Define
\[
Q(G,L):=\sum_{F\in\cI(G)}(-1)^{|F|}\omega_L(F),\qquad R(G,L):=P(G,L)-Q(G,L).
\]
By Lemma~\ref{lem:bc},
\[
R(G,L)=\sum_{F\in\cE(G)}(-1)^{|F|}\omega_L(F).
\]
When all vertices have the same $q$-element list, write $Q(G,q)$ and $R(G,q)$. For a $q$-list assignment $L$, define
\[
\Delta_L^Q(G):=Q(G,L)-Q(G,q),\qquad
\Delta_L^R(G):=R(G,L)-R(G,q).
\]
Thus $\Delta_L(G)=\Delta_L^Q(G)+\Delta_L^R(G)$. We set $Q(\emptyset,L):=1$ and $Q(G,L)$ need not be nonnegative.

Let $H$ be a subgraph of $G$, $u\in V(H)$, and $S$ a finite set of colors. Write $L^{u\leftarrow S}$ for the list assignment on $H$ obtained by replacing $L(u)$ with $S$ and leaving all other lists unchanged. When $S=\{c\}$, write $L^{u\leftarrow c}$. If $S\cap T=\emptyset$, the common colors in the component containing $u$ split into those in $S$ and those in $T$. Thus each forest weight is additive under this split, and
\[
Q(H,L^{u\leftarrow S\cup T})=Q(H,L^{u\leftarrow S})+Q(H,L^{u\leftarrow T}).
\]
In particular, $T=\bigsqcup_{c\in T}\{c\}$ implies $Q(H,L^{u\leftarrow T})=\sum_{c\in T}Q(H,L^{u\leftarrow c})$.

\begin{lemma}\label{lem:recurrence}
The following assertions hold.
\begin{enumerate}
\item If all vertices of $G$ have the same $q$-element list, then
\begin{equation}\label{eq:Qproduct}
Q(G,q)=\prod_{i=1}^n(q-d^+(v_i)).
\end{equation}
\item Let $H:=G-v_1$. If $L$ is a $q$-list assignment on $G$, then
\begin{equation}\label{eq:Qrecurrence}
Q(G,L)=(q-d^+(v_1))Q(H,L)+\sum_{v_j\in N_G(v_1)}\sum_{c\in L(v_j)\setminus L(v_1)}Q(H,L^{v_j\leftarrow c}).
\end{equation}
\end{enumerate}
\end{lemma}
\begin{proof}
Expanding $\prod_{i=1}^n(1+d^+(v_i) z)$ amounts to choosing at most one forward edge from each vertex. These choices correspond bijectively to the sets $F\in\cI(G)$, each contributing $z^{|F|}$. So
\[
\sum_{F\in\cI(G)}z^{|F|}=\prod_{i=1}^n(1+d^+(v_i) z).
\]
Every such $F$ is a forest, and  its weight is $q^{n-|F|}$ if all vertices of $G$ have the same $q$-element list. With $z=-1/q$, we have
\[
Q(G,q)=q^n\sum_{F\in\cI(G)}\left(-\frac1q\right)^{|F|}
=q^n\prod_{i=1}^n\left(1-\frac{d^+(v_i)}q\right)=\prod_{i=1}^n(q-d^+(v_i)).
\]
This proves (i).

For (ii), the smallest vertex $v_1$ has degree at most one in every $F\in\cI(G)$, since all its neighbors follow it in the ordering. If $v_1$ is isolated, then removing it takes away a factor $q$ from the weight. If its only neighbor is $v_j$, deleting it reverses the sign, and the component weight is preserved by replacing $L(v_j)$ with $L(v_j)\cap L(v_1)$. Therefore
\[
Q(G,L)=qQ(H,L)-\sum_{v_j\in N_G(v_1)}Q\big(H,L^{v_j\leftarrow L(v_j)\cap L(v_1)}\big).
\]
The disjoint decomposition $L(v_j)=(L(v_j)\cap L(v_1))\sqcup(L(v_j)\setminus L(v_1))$ and the list-splitting formulas above imply
\[
Q\big(H,L^{v_j\leftarrow L(v_j)\cap L(v_1)}\big)
=Q(H,L)-\sum_{c\in L(v_j)\setminus L(v_1)}Q(H,L^{v_j\leftarrow c}).
\]
Replacing each summand in the preceding expression for $Q(G,L)$, we obtain~\eqref{eq:Qrecurrence}.
\end{proof}

\subsection{A bound with one fixed color and an exact expansion}\label{subsec:fixed}
We first bound each term $Q(H,L^{u\leftarrow c})$ in~\eqref{eq:Qrecurrence} by estimating $P(H,L^{u\leftarrow c})$ and $|R(H,L^{u\leftarrow c})|$ separately. We then expand the recurrence to bound $\Delta_L^Q(G)$.

For an ordered graph $H$, write $s:=|V(H)|$ and $a:=|E(H)|$. Set $J_H:=\sum_{v\in V(H)}\binom{d_H^+(v)}2$. 
In our applications, $H$ is an induced subgraph of $G$ with the inherited ordering, so $d_H^+(v)\le d_G^+(v)\le d$ automatically.

\begin{lemma}\label{lem:fixedcolor}
Let $H$ be a nonempty ordered graph with $s:=|V(H)|$, $a:=|E(H)|$ and $d_H^+(v)\le d$ for every $v\in V(H)$. Let $q>d+1$ be an integer. If a list assignment $M$ satisfies $M(u)=\{c\}$ at one vertex $u$ and $|M(v)|=q$ for $v\in V(H)\setminus\{ u\}$, then
\begin{equation}\label{eq:fixedcolor}
\frac{Q(H,M)}{q^{s-1}}\ge\exp\left(-\frac a{q-d-1}\right)-\frac{J_H}{q^2}\exp(a/q).
\end{equation}
\end{lemma}
\begin{proof}
Assign color $c$ to $u$, then color the remaining vertices in decreasing order. For $x\ne u$, set
\[
b_x:=|\{y\in N_{H-u}(x):y>x\}|+\mathbf1_{\{xu\in E(H)\}}.
\]
Here $b_x$ counts the neighbors already colored when $x$ is reached, so at most $b_x$ colors are forbidden. The first term is at most $d$, and the already colored vertex $u$ contributes at most one more neighbor. Thus $b_x\le d+1$. Each edge of $H-u$ is counted at its smaller endpoint, and each edge incident with $u$ is counted at its other endpoint. Consequently,
\[
\sum_{x\ne u}b_x=e(H-u)+\deg_H(u)=a,\qquad P(H,M)\ge\prod_{x\ne u}(q-b_x).
\]
For $0\le b\le d+1<q$, we have $\log(1-b/q)\ge-b/(q-b)\ge-b/(q-d-1)$. Hence
\begin{equation}\label{eq:fixedgreedy}
P(H,M)\ge q^{s-1}\exp\left(-\frac a{q-d-1}\right).
\end{equation}
Let $F\subseteq E(H)$ be a forest. In the component containing $u$, only $c$ can appear in every list, since $M(u)=\{c\}$. Every other component has at most $q$ such colors, since each of its lists has size $q$. As $(V(H),F)$ has $s-|F|$ components, $\omega_M(F)\le q^{s-1-|F|}$. Every $F\in\cE(H)$ contains a pair $B$ of forward edges with a common initial vertex. Fix such a pair. Every edge set containing $B$ has the unique form $A=B\cup T$, with $T\subseteq E(H)\setminus B$. Each edge outside $B$ can be omitted, with weight $1$, or included, with weight $1/q$. Expanding the product over these independent choices, we obtain
\[
\begin{aligned}
\sum_{\substack{A\subseteq E(H)\\A\supseteq B}}q^{-|A|}
&=q^{-2}\sum_{T\subseteq E(H)\setminus B}q^{-|T|}\\
&=q^{-2}\prod_{e\in E(H)\setminus B}(1+1/q)=q^{-2}(1+1/q)^{a-2}\\
&\le q^{-2}e^{(a-2)/q}\le q^{-2}e^{a/q}.
\end{aligned}
\]
Summing over the $J_H$ pairs, and allowing repeated counts, we have
\[
|R(H,M)|\le q^{s-1}\sum_{F\in\cE(H)}q^{-|F|}
\le q^{s-1}\frac{J_H}{q^2}e^{a/q}.
\]
When $J_H=0$, we have $\cE(H)=\emptyset$ and $R(H,M)=0$. Combining this bound with~\eqref{eq:fixedgreedy} and $Q(H,M)\ge P(H,M)-|R(H,M)|$, we obtain~\eqref{eq:fixedcolor}.
\end{proof}

\begin{lemma}\label{lem:Qbound}
Under the assumptions and notation of Theorem~\ref{thm:comparison},
\begin{equation}\label{eq:Qbound}
\Delta_L^Q(G)\ge Dq^{n-2}\left\{\exp\left(-\frac m{q-d-1}\right)-\frac J{q^2}e^{m/q}\right\}.
\end{equation}
\end{lemma}
\begin{proof}
For $1\le i\le n$, set $G_i:=G[\{v_i,\ldots,v_n\}]$, and set $G_{n+1}:=\emptyset$. Write
\[
D_i:=\sum_{\substack{j>i\\v_iv_j\in E(G)}}\alpha_{v_iv_j},\qquad
a_i:=e(G_{i+1})=\sum_{k>i}d_G^+(v_k),\qquad
J_i:=\sum_{k>i}\binom{d_G^+(v_k)}2.
\]
Then $\sum_{i=1}^nD_i=D$ and $J_i\le J$ for $i\in[n]$. For short, set $d_k=d_G^+(v_k)$ for $1\le k\le n$.

Set $\delta_i:=\Delta_L^Q(G_i)$ and write the additional sum in~\eqref{eq:Qrecurrence}, applied to $G_i$, as
\[
s_i:=\sum_{\substack{j>i\\v_iv_j\in E(G)}}\sum_{c\in L(v_j)\setminus L(v_i)}Q(G_{i+1},L^{v_j\leftarrow c}).
\]
By~\eqref{eq:Qproduct} and~\eqref{eq:Qrecurrence},
\[
Q(G_i,L)=(q-d_i)Q(G_{i+1},L)+s_i,\qquad
Q(G_i,q)=(q-d_i)Q(G_{i+1},q).
\]
Subtracting, we obtain $\delta_i=(q-d_i)\delta_{i+1}+s_i$ for $1\le i\le n$. Since $\delta_{n+1}=0$ and $s_n=0$, we have $\delta_n=0$. Expanding the recurrence, we obtain
\begin{equation}\label{eq:Qexpansion}
\Delta_L^Q(G)=\delta_1=\sum_{i=1}^{n-1}\left(\prod_{k=1}^{i-1}(q-d_k)\right)s_i.
\end{equation}
Since both endpoint lists have size $q$,
\[
\sum_{\substack{j>i\\v_iv_j\in E(G)}}|L(v_j)\setminus L(v_i)|
=\sum_{\substack{j>i\\v_iv_j\in E(G)}}\alpha_{v_iv_j}=D_i.
\]
Thus $s_i$ has $D_i$ terms. For $1\le i\le n-1$, the graph $G_{i+1}$ has $n-i$ vertices, $a_i$ edges, and $J_i$ pairs of forward edges with a common initial vertex. Its maximum forward degree is at most $d$. Applying Lemma~\ref{lem:fixedcolor} to these $D_i$ terms, we obtain
\[
s_i\ge D_iq^{n-i-1}\left\{e^{-a_i/(q-d-1)}-\frac{J_i}{q^2}e^{a_i/q}\right\}.
\]
Set
\[
p_i:=\prod_{k<i}\left(1-\frac{d_k}q\right),\qquad 0<p_i\le1.
\]
All factors $q-d_k$ are positive, and $q^{n-i-1}\prod_{k<i}(q-d_k)=q^{n-2}p_i$. Substituting the bound for $s_i$ into~\eqref{eq:Qexpansion} and dividing by $q^{n-2}$, we obtain
\begin{equation}\label{eq:Qnormalized}
\frac{\Delta_L^Q(G)}{q^{n-2}}\ge\sum_{i=1}^{n-1}D_i p_i
\left\{e^{-a_i/(q-d-1)}-\frac{J_i}{q^2}e^{a_i/q}\right\}.
\end{equation}
The expression in braces in~\eqref{eq:Qnormalized} may be negative, so we estimate its two terms separately. By the logarithmic inequality in the proof of Lemma~\ref{lem:fixedcolor} and $\sum_{k<i}d_k+a_i=m-d_i\le m$,
\[
p_i e^{-a_i/(q-d-1)}\ge\exp\left(-\frac{\sum_{k<i}d_k+a_i}{q-d-1}\right)
\ge e^{-m/(q-d-1)}.
\]
Also, $p_iJ_i e^{a_i/q}\le Je^{m/q}$ by $p_i\le1$, $J_i\le J$ and $a_i\le m$. These two estimates and $\sum_{i=1}^{n-1}D_i=D$ reduce~\eqref{eq:Qnormalized} to~\eqref{eq:Qbound}.
\end{proof}

\subsection{Bounding the remainder difference}\label{subsec:remainder}
We estimate the difference $\Delta_L^R(G)$ directly, so the error bound vanishes when $D=0$. This estimate holds for all positive integers $q$.

\begin{lemma}\label{lem:Rbound}
Let $G$ be an ordered graph with $m\ge1$ edges. For every positive integer $q$ and every $q$-list assignment $L$, with $d,J,D$ defined as in Theorem~\ref{thm:comparison}, we have
\begin{equation}\label{eq:Rbound}
|\Delta_L^R(G)|\le Dq^{n-2}e^{m/q}\left(\frac{d-1}q+\frac J{q^2}\right).
\end{equation}
\end{lemma}
\begin{proof}
By Lemma~\ref{lem:forestloss} and the triangle inequality,
\begin{equation}\label{eq:Rtriangle}
\begin{aligned}
|\Delta_L^R(G)|
&=\left|\sum_{F\in\cE(G)}(-1)^{|F|}\big(\omega_L(F)-q^{n-|F|}\big)\right|\\
&\le\sum_{F\in\cE(G)}\big(q^{n-|F|}-\omega_L(F)\big)\\
&\le q^{n-1}\sum_{F\in\cE(G)}q^{-|F|}\sum_{e\in F}\alpha_e\\
&=q^{n-1}\sum_{e\in E(G)}\alpha_e\sum_{\substack{F\in\cE(G)\\e\in F}}q^{-|F|}.
\end{aligned}
\end{equation}
Fix $e=v_iv_j$ with $i<j$. Every $F\in\cE(G)$ containing $e$ also contains a pair $B$ of forward edges with a common initial vertex. If $e\in B$, there are $d^+(v_i)-1\le d-1$ choices for $B$, and $|\{e\}\cup B|=2$. If $e\notin B$, there are at most $J$ choices, and $|\{e\}\cup B|=3$.

For a fixed $U\subseteq E(G)$, the same expansion over edges outside $U$ as in Lemma~\ref{lem:fixedcolor} yields
\[
\sum_{\substack{A\subseteq E(G)\\A\supseteq U}}q^{-|A|}
=q^{-|U|}\sum_{T\subseteq E(G)\setminus U}q^{-|T|}
=q^{-|U|}(1+1/q)^{m-|U|}\le q^{-|U|}e^{m/q}.
\]
Applying this with $U=\{e\}\cup B$ in the two cases, we obtain
\[
\sum_{\substack{F\in\cE(G)\\e\in F}}q^{-|F|}
\le e^{m/q}\left(\frac{d-1}{q^2}+\frac J{q^3}\right).
\]
A forest may be counted for more than one pair $B$, which is allowed in this upper bound. By~\eqref{eq:Rtriangle} and $\sum_{e\in E(G)}\alpha_e=D$, we obtain~\eqref{eq:Rbound}.
\end{proof}

\begin{proof}[Proof of Theorem~\ref{thm:comparison}]
By Lemmas~\ref{lem:Qbound} and~\ref{lem:Rbound},
\[
\begin{aligned}
\Delta_L(G)&=\Delta_L^Q(G)+\Delta_L^R(G)\\
&\ge\Delta_L^Q(G)-|\Delta_L^R(G)|\\
&\ge Dq^{n-2}\left\{e^{-m/(q-d-1)}-e^{m/q}\left(\frac{d-1}q+\frac{2J}{q^2}\right)\right\}\\
&=Dq^{n-2}\Psi_{m,d,J}(q).
\end{aligned}
\]
The two occurrences of $J/q^2$ come from~\eqref{eq:Qbound} and~\eqref{eq:Rbound}, respectively.

For (ii), suppose that $\Psi_{m,d,J}(q)>0$. If $D>0$, then $P(G,L)-P(G,q)>0$. If $D=0$, the lists at the ends of every edge are equal. All vertices in each  component therefore have the same $q$-element list, and $P(G,L)=P(G,q)$. Thus $P(G,L)=P(G,q)$ if and only if all vertices within each  component have the same list. Taking the minimum over all $q$-list assignments, we obtain $\Pl(G,q)=P(G,q)$. This proves (ii).
\end{proof}

\section{The maximum threshold in terms of the number of edges}\label{sec:edges}
We prove Theorem~\ref{thm:edges} and Corollary~\ref{cor:difference}. For the upper bound, we apply Theorem~\ref{thm:comparison} with a suitable vertex ordering. For the lower bound, we construct lists on $K_{h,t}$ for fixed $h\ge3$ and apply the $h=3$ case.

\subsection{A uniform upper bound for all graphs}
\begin{lemma}\label{lem:ordering}
Every graph with $m\ge1$ edges has a vertex ordering such that
\begin{enumerate}
\item $d\le\sqrt{2m}$ and $J\le(d-1)m/2$.
\item $\chi_\ell(G)\le d+1$.
\end{enumerate}
\end{lemma}
\begin{proof}
Repeatedly remove a vertex of minimum degree from the current induced subgraph, and order the vertices by their removal times. If a nonempty current subgraph $H$ has minimum degree $r\ge1$, then
\[
|V(H)|\ge r+1,\qquad m\ge e(H)\ge\frac{r|V(H)|}2\ge\frac{r(r+1)}2.
\]
Hence $r<\sqrt{2m}$. Vertices removed when the minimum degree is zero have no forward neighbors, so $d\le\sqrt{2m}$. Also,
\[
J=\frac12\sum_{i=1}^n d^+(v_i)(d^+(v_i)-1)\le\frac{d-1}2\sum_{i=1}^n d^+(v_i)=\frac{(d-1)m}2.
\]
For (ii), color the vertices in the reverse order $v_n,v_{n-1},\ldots,v_1$. At most $d$ neighbors have already been colored at each step, so every list of size $d+1$ contains an available color. Therefore $\chi_\ell(G)\le d+1$.
\end{proof}

\begin{proposition}\label{prop:upper}
For every fixed $C>4$, there exists $M_0(C)$ such that, for every $M\ge M_0(C)$, every graph with at most $M$ edges satisfies
\[
\Pl(G,q)=P(G,q)\qquad\text{for every integer }q\ge\left\lceil\frac{CM}{\log M}\right\rceil.
\]
\end{proposition}
\begin{proof}
Set $q_0:=\lceil CM/\log M\rceil$. For an edgeless graph, both coloring functions equal $q^{|V(G)|}$. Suppose $1\le m\le M$, and choose the ordering in Lemma~\ref{lem:ordering}. Then $d\le\sqrt{2M}$, $2J\le\sqrt{2M}\,M$, and $q_0>d+1$ for all sufficiently large $M$, uniformly over these graphs. For $q_0>d+1$, we have $\Psi_{m,d,J}(q_0)>0$ if and only if $\mathcal R<1$, where
\begin{equation}\label{eq:ratio}
\mathcal R:=\exp\left(\frac m{q_0}+\frac m{q_0-d-1}\right)
\left(\frac{d-1}{q_0}+\frac{2J}{q_0^2}\right).
\end{equation}
Set $\varepsilon:=(d+1)/q_0$. Uniformly for $m\le M$, we have $\varepsilon=O(\log M/\sqrt M)=o(1)$ and
\[
\begin{aligned}
\frac m{q_0}+\frac m{q_0-d-1}
&=\frac m{q_0}\left(1+\frac1{1-\varepsilon}\right)\\
&\le\frac{\log M}C\big(2+O(\varepsilon)\big)\\
&=\frac2C\log M+O\left(\frac{(\log M)^2}{\sqrt M}\right).
\end{aligned}
\]
Moreover,
\[
\frac{d-1}{q_0}+\frac{2J}{q_0^2}
\le\frac{\sqrt2\log M}{C\sqrt M}+\frac{\sqrt2(\log M)^2}{C^2\sqrt M}
=O\left(\frac{(\log M)^2}{\sqrt M}\right).
\]
We  obtain
\[
\mathcal R\le M^{2/C+o(1)}O\left(\frac{(\log M)^2}{\sqrt M}\right)
=M^{2/C-1/2+o(1)}=o(1),
\]
by $2/C-1/2<0$ when $C>4$. Thus $\Psi_{m,d,J}(q_0)>0$ for all sufficiently large $M$. The function $\Psi_{m,d,J}(q)$ is increasing for $q>d+1$, so Theorem~\ref{thm:comparison}(ii) implies $\Pl(G,q)=P(G,q)$ for every integer $q\ge q_0$. Also $q_0>d+1\ge\chi(G)$, as required in the definition of $\tau(G)$.
\end{proof}
Since $C>4$ is arbitrary, the upper bound in Theorem~\ref{thm:edges}(i) follows. We prove the explicit bound~\eqref{eq:explicit} in Section~\ref{subsec:explicit} by estimating the ratio in~\eqref{eq:ratio}.

The same comparison gives a smaller asymptotic constant when the degeneracy is bounded. Recall that a graph is \emph{$k$-degenerate} if every nonempty subgraph has a vertex of degree at most $k$.

\begin{corollary}[Graphs of bounded degeneracy]\label{cor:boundeddegeneracy}
For every fixed integer $k\ge1$, uniformly over all $k$-degenerate graphs $G$ with $m$ edges,
\[
\tau(G)\le(2+o(1))\frac{m}{\log m}\qquad(m\to\infty).
\]
\end{corollary}
\begin{proof}
Fix $C>2$ and set $q_0:=\lceil Cm/\log m\rceil$. Choose a degeneracy ordering, so that $d\le k$ and $2J\le(k-1)m$. Substituting these bounds into~\eqref{eq:ratio}, as in the proof of Proposition~\ref{prop:upper}, gives
\[
\mathcal R=O_{k,C}\!\left(m^{2/C-1}(\log m)^2\right)=o(1)
\qquad(m\to\infty).
\]
For sufficiently large $m$, we also have $q_0>k+1\ge\chi(G)$. Theorem~\ref{thm:comparison}(ii) and the monotonicity of $\Psi_{m,d,J}$ therefore yield $\tau(G)\le q_0$. Since $C>2$ is arbitrary, the result follows.
\end{proof}

\subsection{A lower bound from complete bipartite graphs}\label{subsec:bipartitelower}
\begin{proposition}\label{prop:lower}
For every fixed integer $h\ge3$,
\[
\tau(K_{h,t})\ge\left(\frac{h-1}{h}-o(1)\right)\frac t{\log t}\qquad(t\to\infty).
\]
Consequently,
\[
\taumax(m)\ge\left(\frac29-o(1)\right)\frac m{\log m}\qquad(m\to\infty).
\]
\end{proposition}
\begin{proof}
Fix $h\ge3$. Write $t=hs+r$, where $0\le r<h$, set $t_0:=hs$, and choose
\[
q:=\left\lfloor\frac{(h-1)t_0}{h\log t}\right\rfloor.
\]
For sufficiently large $t$, we have $q>h$. Choose a set $C_0$ of $q-h+1$ colors and distinct colors $a_1,\ldots,a_h\notin C_0$. Set
\[
A_i:=C_0\cup\bigl(\{a_1,\ldots,a_h\}\setminus\{a_i\}\bigr)
\qquad(1\le i\le h).
\]
Assign $A_1,\ldots,A_h$ to the $h$ vertices in the first part, respectively. In the other part, assign $A_i$ to $s+1$ vertices if $i\le r$ and to $s$ vertices otherwise. Denote this $q$-list assignment by $L$.

Tuples on the part of size $h$ using only colors in $C_0$ contribute
\[
\sum_{j=1}^h\left\{\begin{matrix}h\\j\end{matrix}\right\}
(q-h+1)_j(q-j)^t
\le P(K_{h,t},q)-(h-1)(q-1)^t.
\]
Compared with~\eqref{eq:ordinarybip}, the $j=1$ term decreases by $(h-1)(q-1)^t$. For $j\ge2$, we have $(q-h+1)_j\le(q)_j$.

Now fix a tuple $\mathbf c=(c_1,\ldots,c_h)\in A_1\times\cdots\times A_h$ using $j$ distinct colors from $C_0$ and $p\ge1$ distinct colors from $\{a_1,\ldots,a_h\}$, where $j+p\le h$. Let $b_i:=|\{c_1,\ldots,c_h\}\cap A_i|$ for $1\le i\le h$. Then $\sum_{i=1}^h b_i=hj+(h-1)p$. Choose $t_0$ vertices in the second part so that each $A_i$ occurs $s$ times. The arithmetic--geometric mean inequality gives
\[
\prod_{i=1}^h(q-b_i)^s\le\left(q-j-\frac{h-1}{h}p\right)^{t_0}.
\]
Let $E(\mathbf c)$ denote the number of proper $L$-colorings of $K_{h,t}$ in which the $i$th vertex of the first part receives color $c_i$ for every $i\in[h]$. Since each of the remaining $r$ vertices has at most $q$ choices, we obtain
\begin{equation}\label{eq:khcontribution}
\frac{E(\mathbf c)}{(q-1)^t}
\le\left(\frac q{q-1}\right)^r
\exp\!\left(-\left(j+\frac{h-1}{h}p-1\right)\frac{t_0}{q-1}\right).
\end{equation}
Our choice of $q$ gives $t_0/(q-1)\ge h\log t/(h-1)$ and $q=O_h(t/\log t)$. Also, $(q/(q-1))^r=1+o(1)$ by $r<h$.

If $j=0$, then $p\ge2$ by $a_i\notin A_i$ for every $i\in[h]$. There are $O_h(1)$ such tuples, and their total normalized contribution in~\eqref{eq:khcontribution} is
\[
O_h\!\left(t^{-(h-2)/(h-1)}\right)=o(1).
\]
If $j\ge1$, then $1\le j\le h-1$ by $j+p\le h$. For each such $j$, the number of tuples is at most $\binom{q-h+1}{j}(j+h)^h=O_h(q^j)$. Since $p\ge1$, their total normalized contribution is at most
\[
O_h\!\left(q^j e^{-(j-1/h)t_0/(q-1)}\right)
=O_h\!\left(\frac{t^{(1-j)/(h-1)}}{(\log t)^j}\right)=o(1).
\]
Summing over these finitely many classes, we obtain
\[
\frac{P(K_{h,t},L)-P(K_{h,t},q)}{(q-1)^t}
\le-(h-1)+o(1)<0
\]
for all sufficiently large $t$. Hence $\tau(K_{h,t})\ge q+1$, and $t_0=t+O_h(1)$ gives the stated bound.
\end{proof}

\begin{proof}[Proof of  Theorem~\ref{thm:khorder}]
 Note that $K_{h,t}$ is $h$-degenerate and has $ht$ edges. Corollary~\ref{cor:boundeddegeneracy} gives
\[
\tau(K_{h,t})\le(2+o(1))\frac{ht}{\log(ht)}
=(2h+o(1))\frac t{\log t}.
\]
Combining this with Proposition~\ref{prop:lower}, the result holds.
\end{proof}

\subsection{The explicit upper bound and the threshold gap}\label{subsec:explicit}
\noindent Proposition~\ref{prop:upper} gives an asymptotic upper bound for any fixed $C>4$. For a bound valid for every $m\ge1$, we take $C=8$ to allow uniform estimates, including small $m$. The use of $\log(m+1)$ also covers $m=1$. The numerical verification is collected in Appendix~\ref{app:explicit}.

\medskip
\begin{proof}[Proof of Theorem~\ref{thm:edges}]
Proposition~\ref{prop:upper} gives the upper bound in~(i). For the lower bound, apply Proposition~\ref{prop:lower} with $h=3$ and $t:=\lfloor m/3\rfloor$. Then $K_{3,t}$ has $3t\le m$ edges, $t\sim m/3$, and $\log t\sim\log m$, so
\[
\taumax(m)\ge\tau(K_{3,t})\ge\left(\frac23-o(1)\right)\frac t{\log t}
=\left(\frac29-o(1)\right)\frac m{\log m}.
\]
This proves~(i). For~(ii), let $G$ have $m\ge1$ edges, and choose the ordering from Lemma~\ref{lem:ordering}. Its parameters satisfy
\[
 d\le\sqrt{2m},\qquad 2J\le(d-1)m.
\]
Fix an integer $q\ge\lceil 8m/\log(m+1)\rceil$. By Theorem~\ref{thm:comparison}, it is enough to show that $q>d+1$ and $\Psi_{m,d,J}(q)>0$.

$\Psi_{m,d,J}(q)>0$ means that the positive contribution in the forest comparison exceeds the error term. As in~\eqref{eq:ratio}, we measure their relative size by
\[
 \mathcal R(q):=
 \exp\!\left(\frac{m}{q}+\frac{m}{q-d-1}\right)
 \left(\frac{d-1}{q}+\frac{2J}{q^2}\right).
\]
Indeed, for $q>d+1$,
\[
 \Psi_{m,d,J}(q)=
 \exp\!\left(-\frac{m}{q-d-1}\right)\bigl(1-\mathcal R(q)\bigr).
\]
Thus the required comparison is exactly $\mathcal R(q)<1$.

Lemma~\ref{lem:explicitratio} gives $q>d+1$ and $\mathcal R(q)<1$ under these bounds on $d$, $J$ and $q$.

It follows that $\Psi_{m,d,J}(q)>0$, so Theorem~\ref{thm:comparison} yields $P_\ell(G,q)=P(G,q)$ for every integer $q\ge\lceil 8m/\log(m+1)\rceil$. Since $\chi(G)\le d+1<q$, the definition of $\tau(G)$ gives~\eqref{eq:explicit}. The quantitative lower bound for $P(G,L)-P(G,q)$ is also recorded in Appendix~\ref{app:explicit}.\end{proof}

\medskip
\begin{proof}[Proof of Corollary~\ref{cor:difference}]
By Lemma~\ref{lem:ordering}, every graph with at most $m$ edges and at least one edge satisfies $\chi_\ell(G)\le\sqrt{2m}+1$. The same inequality holds for edgeless graphs. Hence
\[
\taumax(m)-(\sqrt{2m}+1)\le\deltamax(m)\le\taumax(m).
\]
Since $\sqrt m=o(m/\log m)$ and $\taumax(m)=\Theta(m/\log m)$, division by $\taumax(m)$ proves $\deltamax(m)\sim\taumax(m)$.
\end{proof}

\section{Concluding remarks}
The threshold for $K_{2,t}$ has order $\sqrt t$, while $\tau(K_{h,t})$ has order $t/\log t$ for every fixed $h\ge3$. The largest threshold among graphs with at most $m$ edges has order $m/\log m$, and its lower bound already follows from the case $h=3$ of our construction. For $t\ge4$, Theorem~\ref{thm:k2main} restricts $\tau(K_{2,t})$ to at most two consecutive integers and determines its exact value for all but $O(\sqrt T)$ integers $t\le T$.

For general graphs, we retain the contribution of all forests in $\cI(G)$ and bound the remaining contribution separately. The factor $D$ occurs in both~\eqref{eq:Qbound} and~\eqref{eq:Rbound}, so their comparison reduces to the sign of $\Psi_{m,d,J}(q)$. The bound $J=O(m^{3/2})$ and the exponential factor in~\eqref{eq:ratio} lead to the condition $C>4$ in Proposition~\ref{prop:upper}.

Several questions remain.  Can the exceptions to the rounding formula in Theorem~\ref{thm:k2main}(ii) be determined? For $\taumax(m)$, the bounds leave a gap between the constants $2/9$ and $4$. It remains to determine whether $\taumax(m)\log m/m$ converges and, if it does, to identify its limit.

\section*{Acknowledgement}
This research is supported by the National Natural Science Foundation of China (Grant
12571372).

\section*{Declaration of competing interest}
The authors declare that they have no known competing financial interests or personal
relationships that could have appeared to influence the work reported in this paper.

\section*{Data availability}
No data was used for the research described in the article.

\section*{Declaration of AI use}
The authors used AI tools for preliminary research assistance and auxiliary computations.
All proofs and calculations have been checked by the authors, who take full responsibility for
their correctness.

\clearpage
\appendix
\section{Estimates for the \texorpdfstring{$K_{2,t}$}{K2,t} proof}\label{app:analytic}
This appendix proves the estimates invoked in the proof of Theorem~\ref{thm:k2comparison}.
\begin{lemma}\label{lem:analytic}
Let $A_y,B_y$ and $g_q$ be as defined in Section~3.2. The following estimates hold.
\begin{enumerate}
\item For $0<y\le\frac12$, we have $0<A_y,B_y<1$ and
\[
y\le-\log B_y\le\frac32y,\qquad
A_y\ge1-\frac y2+\frac{y^2}{32},\qquad B_y\ge1-y+\frac{y^2}{32}.
\]
\item For every integer $q\ge3$,
\[
\left(\frac{q-2}{q-1}\right)^{T_0(q)}\le2^{-4(q-1)}\le\frac1{64(q-1)^2},\qquad
\left(\frac{q-2}{q-1}\right)^{T_0(q)/2}\le4^{-(q-1)}.
\]
\item For every integer $q\ge3$ and every real $u\ge0$,
\[
g_q(u,\max\{1,u\})\ge0.
\]
\end{enumerate}
\end{lemma}
\begin{proof}
For (i), the definitions imply $0<A_y,B_y<1$. We first estimate $-\log B_y$ using the identity
\[
-\log B_y=\log(1+y)-\frac34\log(1-y^2).
\]
The inequalities $\log(1+y)\ge y-y^2/2$ and $-\log(1-y^2)\ge y^2$ imply
\[
-\log B_y\ge y-\frac{y^2}2+\frac{3y^2}4=y+\frac{y^2}4\ge y.
\]
For the upper bound, $\log(1+y)\le y$ and $-\log(1-y^2)\le y^2/(1-y^2)$ imply
\[
-\log B_y\le y+\frac{3y^2}{4(1-y^2)}\le y+y^2\le\frac32y.
\]
For the bound on $A_y$, we compare fourth powers. A direct expansion shows
\[
\begin{aligned}
&(1-y)\left(1-\frac{y^2}6\right)-(1+y)\left(1-\frac y2\right)^4\\
&\qquad=\frac{y^2}6(1-2y)(2-y)+\frac{y^4}{48}(5-3y)\ge0.
\end{aligned}
\]
Together with Bernoulli's inequality
\[
\left(1-\frac{y^2}{24}\right)^4\ge1-\frac{y^2}6,
\]
this yields
\[
(1+y)\left(1-\frac y2\right)^4\le(1-y)\left(1-\frac{y^2}{24}\right)^4.
\]
Taking fourth roots and using $1-y/2\ge\frac34$, we obtain
\[
A_y\ge\frac{1-y/2}{1-y^2/24}
=1-\frac y2+\frac{(1-y/2)y^2}{24(1-y^2/24)}\ge1-\frac y2+\frac{y^2}{32}.
\]
For $B_y$, Bernoulli's inequality and $1-y\ge\frac12$ imply
\[
\begin{aligned}
B_y&=(1-y)(1-y^2)^{-1/4}\ge(1-y)\left(1+\frac{y^2}4\right)\\
&=1-y+\frac{(1-y)y^2}4\ge1-y+\frac{y^2}{32}.
\end{aligned}
\]
For (ii), the inequality $\log(1+x)\ge x/(1+x)$ for $x\ge0$ implies
\[
\log\frac q{q-1}=\log\left(1+\frac1{q-1}\right)\ge\frac1q.
\]
Also, $\log(1+x)\le x$ implies
\[
-\log\left(1-\frac1{(q-1)^2}\right)
=\log\frac{(q-1)^2}{q(q-2)}
=\log\left(1+\frac1{q(q-2)}\right)\le\frac1{q(q-2)}.
\]
Since $\frac{q-2}{q-1}\frac q{q-1}=1-\frac1{(q-1)^2}$, we have
\[
\frac{\log\frac{q-2}{q-1}}{\log\left(1-\frac1{(q-1)^2}\right)}
=1+\frac{\log\frac q{q-1}}{-\log\left(1-\frac1{(q-1)^2}\right)}
\ge1+\frac{1/q}{1/[q(q-2)]}=q-1.
\]
By the definition of $T_0(q)$,
\[
T_0(q)\log\left(1-\frac1{(q-1)^2}\right)=-4\log2.
\]
Multiplying the preceding ratio bound by the negative quantity $T_0(q)\log(1-1/(q-1)^2)$ reverses the inequality, so
\[
T_0(q)\log\frac{q-2}{q-1}
\le(q-1)T_0(q)\log\left(1-\frac1{(q-1)^2}\right)=-4(q-1)\log2.
\]
Exponentiating proves
\[
\left(\frac{q-2}{q-1}\right)^{T_0(q)}\le2^{-4(q-1)}.
\]
Taking square roots proves
\[
\left(\frac{q-2}{q-1}\right)^{T_0(q)/2}\le2^{-2(q-1)}=4^{-(q-1)}.
\]
Finally, Bernoulli's inequality implies $2^{q-2}\ge q-1$. Since $q-1\ge2$,
\[
2^{4(q-1)}=16(2^{q-2})^4\ge16(q-1)^4\ge64(q-1)^2,
\]
which proves the remaining bound in (ii).

For (iii), fix an integer $q\ge3$ and set $y:=1/(q-1)$. We use the identity
\[
(1-y^2)^{1/4}B_y=1-y.
\]
If $u\ge1$, then $\max\{1,u\}=u$, and Bernoulli's inequality implies
\[
\begin{aligned}
g_q(u,u)&=yu-1+2\big[(1-y^2)^{1/4}B_y\big]^u-(1-y)^u\\
&=yu-1+(1-y)^u\ge yu-1+(1-yu)=0.
\end{aligned}
\]
If $0\le u\le1$, then $\max\{1,u\}=1$. In this range $B_y^u\ge B_y$, while $\log B_y\le-y<0$ by (i). Consequently,
\[
\begin{aligned}
\frac{\partial g_q}{\partial u}(u,1)
&=y+2(1-y^2)^{1/4}B_y^u\log B_y\\
&\le y+2(1-y^2)^{1/4}B_y\log B_y\\
&=y+2(1-y)\log B_y\\
&\le y-2y(1-y)=y(2y-1)\le0.
\end{aligned}
\]
Thus $g_q(u,1)$ is decreasing on $[0,1]$, and
\[
g_q(u,1)\ge g_q(1,1)=y-1+(1-y)=0.
\]
This completes the proof.
\end{proof}

\section{An estimate for the explicit upper bound}\label{app:explicit}
This appendix supplies the uniform numerical estimate used in Section~\ref{subsec:explicit}.

\begin{lemma}\label{lem:explicitratio}
Let $m\ge1$, $1\le d\le\sqrt{2m}$ and $0\le2J\le(d-1)m$. If $q\ge 8m/\log(m+1)$, then $q>d+1$ and
\[
 \mathcal R(q):=
 \exp\!\left(\frac{m}{q}+\frac{m}{q-d-1}\right)
 \left(\frac{d-1}{q}+\frac{2J}{q^2}\right)
 \le\frac{2211}{2312}<1.
\]
\end{lemma}
\begin{proof}
Write $\ell:=\log(m+1)$. We first control the denominator $q-d-1$. The inequality $\ell\le\sqrt m$ follows from
\[
 \frac{d}{du}\bigl(u-\log(1+u^2)\bigr)
 =\frac{(u-1)^2}{1+u^2}\ge0,
 \qquad u-\log(1+u^2)=0\quad\text{at }u=0.
\]
Hence $q\ge8\sqrt m$, and
\[
 d+1\le\sqrt{2m}+1\le(\sqrt2+1)\sqrt m
 <\frac52\sqrt m\le\frac{5q}{16}.
\]
In particular, $q>d+1$ and $q-d-1\ge11q/16$.

We next eliminate $d$ and $J$ from the ratio. Using the hypotheses and $m/q\le\ell/8$, we obtain
\begin{align*}
 \mathcal R(q)
 &\le \exp\!\left(\frac{27m}{11q}\right)
       \frac{\sqrt{2m}}{q}\left(1+\frac{m}{q}\right)\\
 &\le (m+1)^{27/88}\frac{\sqrt2\,\ell}{8\sqrt m}
       \left(1+\frac{\ell}{8}\right)\\
 &\le \frac14\ell\left(1+\frac{\ell}{8}\right)e^{-17\ell/88}.
\end{align*}
The last inequality uses $m\ge(m+1)/2$. Thus it remains to bound a function of the single variable $\ell$.

Set $a:=17/88$. For $x\ge0$, the maxima of $xe^{-ax}$ and $x^2e^{-ax}$ occur at $x=1/a$ and $x=2/a$, respectively. Consequently,
\[
 \mathcal R(q)\le\frac14\left(\frac1{ae}+\frac1{2a^2e^2}\right)
 <\frac14\left(\frac3{8a}+\frac9{128a^2}\right)
 =\frac{2211}{2312}<1,
\]
where $e>1+1+1/2+1/6=8/3$.
\end{proof}

\noindent\textit{Quantitative consequence.}
For the ordering chosen in Lemma~\ref{lem:ordering}, the same estimate gives
\[
 \Psi_{m,d,J}(q)\ge\frac{101}{2312}
 \exp\!\left(-\frac{m}{q-d-1}\right).
\]
Therefore Theorem~\ref{thm:comparison} yields
\[
 P(G,L)-P(G,q)\ge\frac{101}{2312}Dq^{n-2}
 \exp\!\left(-\frac{m}{q-d-1}\right)
\]
for every $q$-list assignment $L$ whenever $q\ge\lceil 8m/\log(m+1)\rceil$.


\begin{thebibliography}{99}
\bibitem{br} F. Bencs and G. Regts, Improved bounds on the zeros of the chromatic polynomial of graphs and claw-free graphs, \emph{Combinatorial Theory} \textbf{6}(3) (2026), Paper No.~11. \href{https://doi.org/10.5070/C6.69940}{doi:10.5070/C6.69940}.
\bibitem{dz} F. Dong and M. Zhang, An improved lower bound of $P(G,L)-P(G,k)$ for $k$-assignments $L$, \emph{Journal of Combinatorial Theory, Series B} \textbf{161} (2023), 109--119. \href{https://doi.org/10.1016/j.jctb.2023.02.002}{doi:10.1016/j.jctb.2023.02.002}.
\bibitem{donner} Q. Donner, On the number of list-colorings, \emph{Journal of Graph Theory} \textbf{16} (1992), 239--245. \href{https://doi.org/10.1002/jgt.3190160307}{doi:10.1002/jgt.3190160307}.
\bibitem{jpr} M. Jenssen, V. Patel, and G. Regts, Improved bounds for the zeros of the chromatic polynomial via Whitney's Broken Circuit Theorem, \emph{Journal of Combinatorial Theory, Series B} \textbf{169} (2024), 233--252. \href{https://doi.org/10.1016/j.jctb.2024.06.005}{doi:10.1016/j.jctb.2024.06.005}.
\bibitem{upper} H. Kaul, A. Kumar, A. Liu, J. A. Mudrock, P. Rewers, P. Shin, M. S. Tanahara, and K. To, Bounding the list color function threshold from above, \emph{Involve} \textbf{16} (2023), 849--882. \href{https://doi.org/10.2140/involve.2023.16.849}{doi:10.2140/involve.2023.16.849}.
\bibitem{threshold} H. Kaul, A. Kumar, J. A. Mudrock, P. Rewers, P. Shin, and K. To, On the list color function threshold, \emph{Journal of Graph Theory} \textbf{105} (2024), 386--397. \href{https://doi.org/10.1002/jgt.23045}{doi:10.1002/jgt.23045}.
\bibitem{kn} R. Kirov and R. Naimi, List coloring and $n$-monophilic graphs, \emph{Ars Combinatoria} \textbf{124} (2016), 329--340. \href{https://arxiv.org/abs/1004.5183v1}{arXiv:1004.5183v1}.
\bibitem{thomassen} C. Thomassen, The chromatic polynomial and list colorings, \emph{Journal of Combinatorial Theory, Series B} \textbf{99} (2009), 474--479. \href{https://doi.org/10.1016/j.jctb.2008.09.005}{doi:10.1016/j.jctb.2008.09.005}.
\bibitem{wqy} W. Wang, J. Qian, and Z. Yan, When does the list-coloring function of a graph equal its chromatic polynomial, \emph{Journal of Combinatorial Theory, Series B} \textbf{122} (2017), 543--549. \href{https://doi.org/10.1016/j.jctb.2016.08.002}{doi:10.1016/j.jctb.2016.08.002}.
\bibitem{whitney} H. Whitney, A logical expansion in mathematics, \emph{Bulletin of the American Mathematical Society} \textbf{38} (1932), 572--579.
\bibitem{zd} M. Zhang and F. Dong, When chromatic polynomials coincide with list-color functions: a threshold linear in the maximum degree, \href{https://arxiv.org/abs/2609.08540v2}{arXiv:2609.08540v2} (2026).
\end{thebibliography}
\end{document}